\documentclass[a4paper,fleqn]{cas-sc}

\usepackage[authoryear,longnamesfirst]{natbib}
\usepackage{hyperref}

\newtheorem{theorem}{Theorem}[section]
\newtheorem{lemma}[theorem]{Lemma}
\newtheorem{proposition}[theorem]{Proposition}

\newtheorem{conjecture}[theorem]{Conjecture}
\newproof{proof}{Proof}

\newcommand{\F}{\mathbb F}
\newcommand{\Norm}{\operatorname{N}}
\newcommand{\ord}{\operatorname{ord}}

\def\tsc#1{\csdef{#1}{\textsc{\lowercase{#1}}\xspace}}
\tsc{WGM}
\tsc{QE}

\begin{document}
\let\WriteBookmarks\relax
\def\floatpagepagefraction{1}
\def\textpagefraction{.001}

\shorttitle{Proof of the Henderson-Matthews Conjecture}    

\shortauthors{C. Fan and Q. Wang}  

\title [mode = title]{Proof of the Henderson--Matthews  Conjecture for Dickson Polynomials of the Second Kind in the Relative Cubic Case}  



%

\author[1]{Cuiling Fan}[orcid=0000-0001-8467-9871]



\ead{cuilingfan@163.com}



\affiliation[1]{organization={School of Mathematics},
            addressline={Southwest Jiaotong University}, 
            city={Chendu},
            postcode={610031}, 
            country={China}}

\author[2,3]{Qi Wang}[orcid=0000-0001-9780-5443]

\cormark[2]


\ead{wangqi@sustech.edu.cn}



\affiliation[2]{organization={Department of Computer Science and Engineering},
            addressline={Southern University of Science and Technology}, 
            city={Shenzhen},
            postcode={518055}, 
            country={China}}

\affiliation[3]{organization={National Center for Applied Mathematics Shenzhen},
            addressline={Southern University of Science and Technology}, 
            city={Shenzhen},
            postcode={518055}, 
            country={China}}

\cortext[2]{Corresponding author}



\begin{abstract}
Let \(p\) be an odd prime and \(e\ge1\). Put \(r=p^e\), and 
\(q=r^3\).  We prove the Henderson--Matthews conjecture in this relative cubic setting for Dickson polynomials of the second kind \(E_k(X,a)\) with nonsquare parameter over
\(\F_q\).  More precisely, if \(a\in\F_q^*\) is a nonsquare and 
$k+1\equiv \pm r(r+1)\pmod{q-1}$, $k+1\equiv \pm r(r-1)\pmod{q+1}$ 
with independent signs, then \(E_k(X,a)\) is a permutation polynomial over
\(\F_q\).
Starting from the
parametrization \(x=u+a/u\) and the normalization \(z=u^2/a\), we reduce the permutation
problem to the injectivity of a rational square map on two odd cosets modulo the involution
\(z\mapsto z^{-1}\).  The relative cubic exponents
\((r^3-1)/(r-1)\) and \((r^3+1)/(r+1)\) force  the restrictions of this map to the two odd cosets into the same rational square form.  Equality of two values then yields a linear fractional relation, and compatibility with the $r$-Frobenius forces only the identifications $z=w$ and $z=w^{-1}$ within each odd coset and excludes all cross-coset collisions.
\end{abstract}



\begin{keywords}
Dickson polynomial of the second kind \sep permutation polynomial \sep finite field \sep Henderson--Matthews  conjecture \sep  nonsquare parameter
\end{keywords}

\maketitle

\section{Introduction}\label{sec:1}
Let \(q\) be a prime power, and let \(\F_q\) denote the  finite field with \(q\) elements. A polynomial \(f\in \F_q[X]\) is called a
permutation polynomial  if the induced map \(x\mapsto f(x)\) is a bijection on \(\F_q\).  Permutation polynomials are closely connected with finite geometry, coding theory, cryptography, combinatorial designs, and related areas of discrete mathematics; see, for example, \citet{LidlMullen1988,LidlNiederreiter1997,DingWangXiang2007,MZieve2008,DingPottWang2015,DingQuWang2015,Hou2015}.
Dickson polynomials form one of the classical structured families of polynomials over finite fields. They are finite-field analogues of Chebyshev polynomials and satisfy explicit functional identities and composition laws; see \cite{LidlMullenTurnwald1993}. They also occur in the theory of exceptional polynomials and Schur-type questions~\citep{FriedGuralnickSaxl1993,Turnwald1995}. These special structural features make their permutation behavior a natural subject of study.

There are two classical kinds of Dickson polynomials. The Dickson polynomial of the first kind \(D_k(X,a)\), characterized by the identity
\begin{equation}\label{eq-first-para}
D_k\left(u+\frac{a}{u},a\right)=u^k+\left(\frac{a}{u}\right)^k,	
\end{equation}
has a simple complete criterion:
 for \(a\ne0\), \(D_k(X,a)\) permutes \(\F_q\) if and only
if \(\gcd(k,q^2-1)=1\)~\citep{LidlMullenTurnwald1993}.
For  the second kind,  the same parametrizing variable \(x=u+a/u\) is still available,  but no comparably simple permutation criterion is known in
general.  We now recall the definition and the corresponding parametrization.

For an integer \(k\ge 0\) and a parameter \(a\in\F_q\), the Dickson polynomial of
the second kind $E_k(X,a)$ over \(\F_q\) is defined by
\[
E_k(X,a)=\sum_{i=0}^{\lfloor k/2\rfloor}
\binom{k-i}{i}(-a)^iX^{k-2i}.
\]
It is  characterized
by the standard parameterization
\begin{equation}\label{eq:param}
	E_k\left(u+\frac{a}{u},a\right)
=\frac{u^{k+1}-(a/u)^{k+1}}{u-a/u},
\end{equation}
with the exceptional values interpreted polynomially. Unlike the first-kind identity \eqref{eq-first-para}, the second-kind
parametrization contains an additional denominator, which makes its permutation
behavior considerably harder to analyze.

From now on, assume that \(q\) is  odd. We call two polynomials
{\em permutation-equivalent} over $\F_q$ if one permutes  \(\F_q\) exactly when the other does. Let \(\eta\) denote the quadratic character of \(\F_q\).
Henderson and Matthews
\citep{HendersonMatthews1998} proved that, if \(a,b\in\F_q^*\) and
\(\eta(ab)=1\), then \(E_k(X,a)\) and
\(E_k(X,b)\) are permutation-equivalent over \(\F_q\). Thus, the
permutation problem for Dickson polynomials of the second kind naturally separates into the square and nonsquare cases.

For square parameters, the problem reduces to the normalized Chebyshev setting \(a=1\).  Complete congruence criteria are known for
\(q=p\) and for \(q=p^2\) with \(p\geq7\)~\citep{Cohen1994, Cohen1995, Cipu2004, CipuCohen2008}, whereas the problem over  higher extensions is only partially understood~\citep{HendersonMatthews1995, CoulterMatthews2002}.

By contrast, the nonsquare-parameter case is less well understood and is the focus of the present paper. To describe the known results and the conjecture addressed below, we recall the sign-class language of Henderson and Matthews \citep{HendersonMatthews1998}. Assume that \(\eta(a)=-1\). Let \(k_1\) and \(k_2\) denote the residue classes of $k+1$ modulo $q-1$ and $q+1$, respectively, and define 
\[A(k)=\left\{(\varepsilon_1k_1,\varepsilon_2 k_2):\varepsilon_1,\varepsilon_2\in\{\pm1\}\right\},\]
which is called the {\em sign class} of $k$.
Henderson and Matthews~\citep{HendersonMatthews1998} proved that if $k$ and $k'$ have the same sign class, then $E_k(X,a)$ and $E_{k'}(X,a)$ are permutation-equivalent over $\F_q$.

Since $E_1(X,a)=X$, the sign class represented by \((2,2)\)  is always a permutation class. In 1998, Henderson and Matthews proposed  a further family of candidate permutation sign classes in the relative cubic case $q=p^{3e}$. In the form restated by Coulter
and Matthews \citep{CoulterMatthews2002}, the conjecture is as follows.

\begin{conjecture}[\cite{HendersonMatthews1998}, restated by~\cite{CoulterMatthews2002}]\label{conj}
Let $p$ be an odd prime, let \(e\geq1\), and set $q=p^{3e}$. Let $a\in\F_q^*$ be a nonsquare. If the pair $\bigl(p^e(p^e+1),p^e(p^e-1)\bigr)$ belongs to the sign class of $k$, then the polynomial \(E_k(X,a)\) is a permutation polynomial over \(\F_q\).
\end{conjecture}

Writing
\(r=p^e\), the sign-class condition in Conjecture~\ref{conj} is equivalent to the two congruences below. The
following main theorem therefore proves the Henderson-Matthews conjecture.

\begin{theorem}\label{thm}
Let \(p\) be an odd prime, let \(e\ge1\), put \(r=p^e\), and let
\(q=p^{3e}=r^3\). Let \(k\geq0\) be an integer, and let \(a\in\F_q^*\) be a nonsquare. If
\[
k+1\equiv \pm r(r+1)\pmod{q-1},\qquad
k+1\equiv \pm r(r-1)\pmod{q+1},
\] where the two signs are chosen independently,
then \(E_k(X,a)\) is a permutation polynomial over \(\F_q\).
\end{theorem}

By the sign-class invariance recalled above, it suffices to consider the positive representative. We therefore  put \(N=k+1\) and assume {that}
\[
N\equiv r(r+1)\pmod{q-1},\qquad
N\equiv r(r-1)\pmod{q+1}.
\]
Since \(q\) and \(r\) are odd, the first congruence implies that \(N\) is even, so \(E_{N-1}(X,a)\) is an odd polynomial.

We briefly outline the proof.  Starting from the parametrization
\(x=u+a/u\), the  auxiliary parameter \(u\) lies on one of the two branches $u^{q-1}=1$ or $u^{q+1}=a$. After the normalization
\(
z=u^2/a,
\)
these branches  become, in the nonsquare case,  the two odd cosets
\[
C_-=\{z\in\F_q^*:z^{(q-1)/2}=-1\},
\qquad
C_+=\{z\in\mu_{q+1}:z^{(q+1)/2}=-1\},
\] where \(\mu_{q+1}=\{z\in\F_{q^2}:z^{q+1}=1\}\).
The involution \(u\mapsto a/u\) becomes \(z\mapsto z^{-1}\), and  the permutation problem for \(E_{N-1}(X,a)\) is reduced to an injectivity problem for a rational  square map \(P_N\) on the quotient
\[
(C_-\cup C_+)/\langle z\mapsto z^{-1}\rangle.
\]
This reduction is valid over every finite field of odd order, and we use it as the starting point for the relative cubic argument.

The second step is specific to the relative cubic setting \(q=r^3\). The Henderson-Matthews congruences interact with the exponents
\[r^2+r+1=(r^3-1)/(r-1),\qquad r^2-r+1=(r^3+1)/(r+1).\]
As a result, the restrictions of  \(P_N\) to the two odd cosets take the same rational square form:
\[
P_N(z)=\frac{(z-\lambda_{\pm}(z))^2}{\lambda_{\pm}(z)(z-1)^2},
\]
with the appropriate  parameter \(\lambda_{\pm}(z)\) on each component. We refer to this common form as {\em the relative cubic norm collapse}.

It remains to prove injectivity on the quotient
by \(z\mapsto z^{-1}\) and to exclude cross-coset collisions. We achieve
this by a Frobenius-compatible linear fractional  rigidity argument:
equality of two collapsed square-map values  gives a linear fractional relation, and the \(r\)-Frobenius relations force only the  trivial identifications
\(z=w\) and \(z=w^{-1}\) within each odd coset, while ruling out   all cross-coset collisions.

The remainder of this paper is organized as follows. Section~\ref{sec:2} develops the odd-coset square-map reduction over finite fields of odd order. Section~\ref{sec:3} specializes this reduction to the Henderson--Matthews sign class and proves the relative cubic norm collapse. Section~\ref{sec:4} proves the remaining injectivity assertions: the square map is injective on each odd coset modulo \(z\mapsto z^{-1}\), and no cross-coset collision occurs. Section~\ref{sec:5} completes the proof of Theorem~\ref{thm}. The factorization identities used in Section~\ref{sec:4} are collected in Appendix~A.


\section{The odd-coset square-map reduction over odd finite fields}\label{sec:2}

Throughout this section, let \(q\) be an odd prime power and let \(a\in\F_q^*\) be a
nonsquare. We establish the odd-coset square-map reduction  and formulate  the resulting permutation criterion, which will be applied to the relative cubic setting in Sections \ref{sec:3} and \ref{sec:4}.

We begin with  the standard parametrization (\ref{eq:param}).
For each \(x\in \F_q\), choose \(u\in\F_{q^2}^*\) with
\[
 x=u+\frac au.
 \] The elements $u$ and $a/u$ are the two roots of $T^2-xT+a\in \F_q[T]$. Hence the $q$-Frobenius permutes these {two} roots, and therefore, we have
\[u^q=u\qquad \text{or}\qquad u^q=\frac{a}{u}.\]
Equivalently, we have
\begin{equation}\label{eq:torus-factor}
 u^{q-1}=1\qquad \text{or}\qquad u^{q+1}=a.
\end{equation}
  We now introduce the normalization
\[
 z=\frac{u^2}{a}.
\]
Then the variables \(x\) and \(z\) are  related by
\begin{equation}\label{eq:x-square}
 x^2=a\frac{(z+1)^2}{z}.
\end{equation}

Since \(a\) is a nonsquare in \(\F_q\), we have
\[a^{(q-1)/2}=-1,\qquad a^{(q+1)/2}=-a.\]
If \(u^{q-1}=1\), then \(z\in\F_q^*\) and
\[
z^{(q-1)/2}
=\left(\frac{u^2}{a}\right)^{(q-1)/2}
=\frac{u^{q-1}}{a^{(q-1)/2}}
=-1.
\]
If \(u^{q+1}=a\), then
\[z^{q+1}
=\left(\frac{u^2}{a}\right)^{q+1}
=\frac{(u^{q+1})^2}{a^{q-1}\cdot a^2}
=1,
\]
and
\[
z^{(q+1)/2}
=\left(\frac{u^2}{a}\right)^{(q+1)/2}
=\frac{u^{q+1}}{a^{(q+1)/2}}
=-1.
\]
Hence the two branches in
\eqref{eq:torus-factor} give  the following two odd cosets
\[
 C_-:=\{z\in \F_q^*:z^{(q-1)/2}=-1\},
\]
and
\[
 C_+:=\{z\in\mu_{q+1}:z^{(q+1)/2}=-1\},
\]
 where $\mu_{q+1}:=\{z\in\F_{q^2}^*:z^{q+1}=1\}$. Moreover, we remark that \(C_-\cap C_+=\emptyset\). Since \(\F_q^*\cap \mu_{q+1}=\{\pm1\}\), the element \(1\) lies in neither odd coset, and \(-1\) lies in exactly one of them because \((q-1)/2\) and \((q+1)/2\) have opposite parity.

\begin{lemma}\label{lem:quotient}
Let ${\cal S}_q=\{x^2: x\in\F_q\}$. For \(z\in C_-\cup C_+\), define
\[
 \Phi(z)=a\frac{(z+1)^2}{z}.
\]
Then \(\Phi(z)\in {\cal S}_q\), and
\(\Phi(z)=\Phi(z^{-1})\).  Moreover, $\Phi$ induces a bijection
\[(C_-\cup C_+)/\langle z\mapsto z^{-1}\rangle \longrightarrow {\cal S}_q.\]
The unique fixed  orbit is represented by  \(z=-1\), and it corresponds to \(x=0\).  \end{lemma}

\begin{proof}
The identity \(\Phi(z)=\Phi(z^{-1})\) is immediate.  If \(z\in C_-\), then
\(z\in \F_q^*\) is a nonsquare and \(a\) is also a nonsquare.  Hence, \(a/z\) is a
square in \(\F_q^*\), and then \(\Phi(z)=(a/z)(z+1)^2\) is a square in \(\F_q\).
If \(z\in C_+\), then \(az\) is a square in \(\F_{q^2}\).  Indeed,
\((az)^{(q^2-1)/2}=1\), because \(a\in \F_q^*\) and \(z\in\mu_{q+1}\).  Choose
\(u\in\F_{q^2}^*\) such that \(u^2=az\).  Since
\(a^{(q-1)/2}=-1\) and \(z^{(q+1)/2}=-1\), we get
\[
 u^{q+1}=(az)^{(q+1)/2}=a^{(q+1)/2}z^{(q+1)/2}=(-a)(-1)=a.
\]
Thus, \(u^q=a/u\), so \(x=u+a/u\in \F_q\), and \(x^2=\Phi(z)\).  Hence \(\Phi(z)\)
is again a square in \(\F_q\).

Conversely, let $x\in\F_q$. Any root $u\in\F_{q^2}^*$ of \(U^2-xU+a=0\) gives \(z=u^2/a\in C_-\cup C_+\) and \(\Phi(z)=x^2\). Thus, the induced map is surjective.

For a fixed square
\(x^2\), its preimages satisfy \[
 aZ^2+(2a-x^2)Z+a=0.
\]
The two  roots have the product \(1\). If $x\neq0$, neither root is $-1$; nor can a root be $1$, since $\Phi(1)=4a$ is a nonsqaure. Hence the two roots are distinct and form the orbit $\{z,z^{-1}\}$. If $x=0$, the equation becomes $a(Z+1)^2=0$, so $z=-1$, which belongs to exactly one of $C_-$ and $C_+$. This proves the claimed bijection.
\qed
\end{proof}

\begin{lemma}\label{lem:square}
  Let \(N\) be a positive even integer. For $x=u+a/u$ and $z=u^2/a\in C_-\cup C_+$, {it holds that}
 \[
 E_{N-1}\left(x,a\right)^2=a^{N-1}P_N(z),
\]
where
\begin{equation}\label{eq:PN}
 P_N(z)=\frac{z(z^{N/2}-z^{-N/2})^2}{(z-1)^2}
       =z^{1-N}\left(\frac{z^N-1}{z-1}\right)^2.
\end{equation}
Moreover,
\begin{equation}\label{eq:P-involution}
 P_N(z^{-1})=P_N(z).
\end{equation}
\end{lemma}

\begin{proof}
By \eqref{eq:param}, we have
\begin{equation}\label{eq-para}
E_{N-1}\left(u+\frac au,a\right)
 =\frac{u^N-(a/u)^N}{u-a/u}.	
\end{equation}
Since \(u^2=az\), one has
\[
 u^N=a^{N/2}z^{N/2},
 \qquad
 (a/u)^N=a^{N/2}z^{-N/2},
\]
and
\[
 (u-a/u)^2=a\frac{(z-1)^2}{z}.
\]
Squaring both sides of \eqref{eq-para} gives the formula in \eqref{eq:PN}.  Finally, we have
\[
 P_N(z^{-1})=
 z^{-1}\frac{(z^{-N/2}-z^{N/2})^2}{(z^{-1}-1)^2}
 =z\frac{(z^{N/2}-z^{-N/2})^2}{(z-1)^2}=P_N(z),
\]
which proves \eqref{eq:P-involution}.
\qed 
\end{proof}

The preceding formula reduces the problem to the induced map on the nonzero squares of $\F_q$. To pass from this square-map information back to the original
polynomial, we use the following elementary criterion for odd functions over
finite fields of odd characteristic.

\begin{lemma}\label{lem:odd-square}
Let \(\F_q\) be a finite field of odd characteristic, and let \(f\in \F_q[X]\) be an odd polynomial.  Then \(f\) permutes \(\F_q\) if and only if \(f(x)\ne0\) for all
\(x\ne0\) and the induced map
\[
 (\F_q^*)^2\longrightarrow (\F_q^*)^2:
 \quad
 x^2\longmapsto f(x)^2
\]
is a permutation.
\end{lemma}

\begin{proof}
If $f$ is a permutation, then 0 is its unique zero. Moreover, equality $f(x)^2=f(y)^2$ gives $f(y)=\pm f(x)$, and oddness implies $y=\pm x$; hence $x^2=y^2$.
 Conversely, suppose that the induced square map is
a permutation and \(f(x)\ne0\) for \(x\ne0\).  If \(f(x)=f(y)\), then
\(f(x)^2=f(y)^2\), so \(x^2=y^2\).  Thus \(y=\pm x\).  If \(y=-x\ne x\), then
\(f(y)=f(-x)=-f(x)\), contradicting \(f(y)=f(x)\ne0\).  Hence \(x=y\), so \(f\) is
injective and thereby bijective.
\qed
\end{proof}

The preceding lemmas can be packaged as the following square-map criterion. {In fact, this}
 is the bridge between the permutation problem for $E_{N-1}(X,a)$ and the two odd cosets defined above.

\begin{proposition}\label{prop:square-map-criterion}
Let \(N\) be a positive even integer.  Then \(E_{N-1}(X,a)\) is a permutation polynomial over \(\F_q\) if and only if \(P_N\) satisfies the following  conditions on \(C_-\cup C_+\):
\begin{enumerate}[(i)]
\item \(P_N(z)=0\) if and only if \(z=-1\);
\item \(P_N\) is injective on the quotient
\[
 (C_-\cup C_+)/\langle z\mapsto z^{-1}\rangle
\]
away from the orbit represented by \(z=-1\).
\end{enumerate}
\end{proposition}

\begin{proof}
By Lemma~\ref{lem:quotient}, the nonzero square classes in \(\F_q\) are
parametrized by the non-fixed orbits of \(C_-\cup C_+\) under
\(z\mapsto z^{-1}\).  By Lemma~\ref{lem:square}, since \(a^{N-1}\) is fixed and nonzero, equality of the two induced square values
 is equivalent to equality of the corresponding \(P_N\)-values.

Condition \textup{(i)} is equivalent to  \(E_{N-1}(x,a)\ne0\) for every \(x\ne0\), while   condition \textup{(ii)} is equivalent to injectivity of
\[
 (\F_q^*)^2\longrightarrow (\F_q^*)^2 :
 \quad
 x^2\longmapsto E_{N-1}(x,a)^2.
\] Since $(\F_q^*)^2$ is finite, it is therefore bijective.
Moreover, \(N-1\) is odd, so
\(E_{N-1}(X,a)\) is an odd polynomial. The result therefore follows  form  Lemma~\ref{lem:odd-square}.
\qed 
\end{proof}

We conclude this section with a direct square-map version of sign-class invariance.

\begin{lemma}\label{lem:sign-square}
Let \(N_1,N_2\) be positive even integers such that
\[
 N_2\equiv \pm N_1\pmod{q-1},
 \qquad
 N_2\equiv \pm N_1\pmod{q+1},
\]
with signs chosen independently.  Then
\[
 P_{N_2}(z)=P_{N_1}(z)
\]
for every \(z\in C_-\cup C_+\), where the congruence modulo \(q-1\) is used on
\(C_-\), and the congruence modulo \(q+1\) is used on \(C_+\).  Consequently, the square-map conditions in
Proposition~\ref{prop:square-map-criterion} depend only on the sign class of
\(k\).
\end{lemma}

\begin{proof}
We prove the assertion on \(C_-\). The proof on \(C_+\) is similar, with
\(q-1\) replaced by \(q+1\).  Let \(z\in C_-\).  If
\(N_2\equiv N_1\pmod{q-1}\), the assertion is immediate.  If
\(N_2\equiv -N_1\pmod{q-1}\), then \(z^{N_2}=z^{-N_1}\), and hence
\begin{eqnarray*}
\lefteqn{P_{N_2}(z) =z^{1+N_1}\left(\frac{z^{-N_1}-1}{z-1}\right)^2 =z^{1+N_1}z^{-2N_1}\left(\frac{z^{N_1}-1}{z-1}\right)^2} \\
& & = P_{N_1}(z).
\end{eqnarray*}
Thus, \(P_N\) is unchanged by an independent sign change on the relevant cyclic component. 
\qed
\end{proof}


\section{Relative cubic square-map collapse}\label{sec:3}

In this section, we now specialize the odd-coset square-map reduction  to the
Henderson--Matthews sign class in the relative cubic setting. Throughout this section, let \(q=r^3\) and \(r=p^e\), where \(p\) is an odd prime and \(e\ge1\). By Lemma~\ref{lem:sign-square},
it suffices to consider the positive sign representative. Thus let $N$ be a positive even integer satisfying
\begin{equation}\label{eq:positive-congruences}
N\equiv r(r+1)=r^2+r\pmod{q-1},
\qquad
N\equiv r(r-1)=r^2-r\pmod{q+1}.
\end{equation}
We show that these congruences put the restrictions of
\(P_N\) to \(C_-\) and \(C_+\) into the same rational square form.

We first compute the restriction of \(P_N\) to \(C_-\), where \(r^2+r+1=(r^3-1)/(r-1)\) is the relative norm exponent from \(\F_q\) to \(\F_r\).

\begin{lemma}\label{lem:collapse-minus}
For \(z\in C_-\), define
\[
 \lambda_-(z)=z^{r^2+r+1}=\Norm_{\F_q/\F_r}(z).
\]
Then \(\lambda_-(z)\) is a nonsquare in \(\F_r^*\), and
\begin{equation}\label{eq:collapse-minus}
 P_N(z)=\frac{(z-\lambda_-(z))^2}{\lambda_-(z)(z-1)^2}.
\end{equation}
\end{lemma}

\begin{proof}
On \(C_-\), exponents may be reduced modulo \(q-1=r^3-1\).  By
\eqref{eq:positive-congruences}, we have
\[
 P_N(z)=z^{1-(r^2+r)}\left(\frac{z^{r^2+r}-1}{z-1}\right)^2.
\]
Let \(\lambda_-(z)=z^{r^2+r+1}\).  Then \(z^{r^2+r}=\lambda_-(z)/z\), so we have
\[
 z^{1-(r^2+r)}=\frac{z^2}{\lambda_-(z)},
 \qquad
 z^{r^2+r}-1=\frac{\lambda_-(z)-z}{z}.
\]
Substitution gives \eqref{eq:collapse-minus}.  Moreover,
\[
 \lambda_-(z)^{(r-1)/2}=z^{(r^2+r+1)(r-1)/2}=z^{(q-1)/2}=-1,
\]
because \(z\in C_-\). Thus \(\lambda_-(z)\) is a nonsquare in \(\F_r^*\).
\qed 
\end{proof}

We next compute the restriction of \(P_N\) to \(C_+\). The corresponding exponent is \(r^2-r+1=(r^3+1)/(r+1)\), which plays an analogous role for the cyclic group \(\mu_{q+1}\).

\begin{lemma}\label{lem:collapse-plus}
For \(z\in C_+\), put
\[
 \lambda_+(z)=z^{r^2-r+1}.
\]
Then
\[
 \lambda_+(z)\in\mu_{r+1},
 \qquad
 \lambda_+(z)^{(r+1)/2}=-1,
\]
and
\begin{equation}\label{eq:collapse-plus}
 P_N(z)=\frac{(z-\lambda_+(z))^2}{\lambda_+(z)(z-1)^2}.
\end{equation}
\end{lemma}

\begin{proof}
On \(C_+\), exponents may be reduced modulo \(q+1=r^3+1\).  By
\eqref{eq:positive-congruences}, the same calculation as in
Lemma~\ref{lem:collapse-minus}, with \(\lambda_+(z)=z^{r^2-r+1}\), gives
\eqref{eq:collapse-plus}.  Moreover, since
\[
 (r^2-r+1)(r+1)=r^3+1=q+1, 
\]
we then have \(\lambda_+(z)^{r+1}=1\), and further \(\lambda_+(z)\in\mu_{r+1}\).  Since \(z\in C_+\), it follows that
\[
 \lambda_+(z)^{(r+1)/2}=z^{(r^2-r+1)(r+1)/2}=z^{(q+1)/2}=-1.
\] This proves the claim.
\qed 
\end{proof}

The two  lemmas show that the Henderson--Matthews congruences convert
the two different cyclic components into the common form
\[
P_N(z)=\frac{(z-\lambda_\pm(z))^2}
{\lambda_\pm(z)(z-1)^2}
\qquad (z\in C_\pm).
\]
We refer to this common form as the {\em relative cubic square-map collapse}.

Before turning to injectivity, we verify the zero condition in Proposition~\ref{prop:square-map-criterion} in the following lemma.

\begin{lemma}\label{lem:zero}
For any  \(z\in C_-\cup C_+\),
\[
 P_N(z)=0
 \quad {\rm if~and~only~if} \quad
 z=-1.
\]
\end{lemma}

\begin{proof}
Since \(1\) lies in neither odd coset, \eqref{eq:PN} gives \(P_N(z)=0\) if
and only if \(z^N=1\).  On \(C_-\), by \eqref{eq:positive-congruences},
\(z^N=1\) implies that \(\ord(z)\mid\gcd(r(r+1),r^3-1)=2\).  Since \(z\ne1\), this
gives \(z=-1\).  On \(C_+\), similarly, we have
\(\ord(z)\mid\gcd(r(r-1),r^3+1)=2\), and again \(z=-1\).

Conversely, the integers \((q-1)/2\) and \((q+1)/2\) have
opposite parity. Therefore, \(-1\) belongs to exactly one of
\(C_-\) and \(C_+\). Since \(N\) is even, we have 
\(
(-1)^N=1.\)
As \(-1\ne1\), \eqref{eq:PN} then gives
\(P_N(-1)=0.\)
This proves the equivalence.
\qed 
\end{proof}

The collapse formulas and Lemma~\ref{lem:zero} provide the explicit form and the zero condition required by Proposition \ref{prop:square-map-criterion}.
It remains to prove
injectivity modulo $z\mapsto z^{-1}$ on each odd coset and to exclude collisions between \(C_-\) and
\(C_+\). These questions will be addressed in the next section.

\section{Frobenius-compatible linear fractional rigidity}\label{sec:4}

The collapse formulas reduce the remaining task to an injectivity problem for the resulting  square maps. We must show that equality of two \(P_N\)-values forces only   \(w=z\) and \(w=z^{-1}\) within each odd coset, and also show that no
cross-coset collision can occur.

We first record the square-root choices needed to convert equality of two collapsed square-map values into a linear fractional relation.


\begin{lemma}\label{lem:square-root-choices}
The following assertions hold.
\begin{enumerate}[(i)]
\item If \(\lambda,\mu\in\F_r^*\) are nonsquares, then \(\mu/\lambda\) is a
square in \(\F_r^*\).
\item If \(\lambda,\mu\in\mu_{r+1}\) satisfy
\(\lambda^{(r+1)/2}=\mu^{(r+1)/2}=-1\), then \(\mu/\lambda\) is a square in
\(\mu_{r+1}\).
\item If \(\lambda\in\F_r^*\) is a nonsquare and \(\mu\in\mu_{r+1}\) satisfies
\(\mu^{(r+1)/2}=-1\), then \(\mu/\lambda\) is a square in \(\F_{r^2}^*\).
\end{enumerate}
\end{lemma}

\begin{proof}
The first assertion follows because the quotient of two nonsquares in the cyclic
group \(\F_r^*\) is a square.  For the second, \(\mu_{r+1}\) is cyclic of even
order, and the elements satisfying \(\alpha^{(r+1)/2}=-1\) form the nonsquare
coset.  The quotient of two elements in this coset is a square in \(\mu_{r+1}\).

For the third assertion, view both \(\lambda\) and \(\mu\) as elements of
\(\F_{r^2}^*\).  Since \(\mu^{r+1}=1\), we have
\[
 \mu^{(r^2-1)/2}=(\mu^{r+1})^{(r-1)/2}=1.
\]
Since \(\lambda\in\F_r^*\), it then follows that
\[
 \lambda^{(r^2-1)/2}=(\lambda^{r-1})^{(r+1)/2}=1.
\]
Thus \((\mu/\lambda)^{(r^2-1)/2}=1\), so \(\mu/\lambda\) is a square in
\(\F_{r^2}^*\). 
\qed
\end{proof}

Once a square root \(d\) of the parameter ratio has been chosen, the equality of
two collapsed square-map values can be linearized. For parameters \(\lambda\)
and \(d\), define
\begin{equation}\label{eq:Tdef}
T_{\lambda,d}(X)=
\frac{d(\lambda d-1)X+\lambda d(1-d)}
{(1-d)X+\lambda d-1}.
\end{equation}
Under the hypotheses of the following lemma, this expression defines a nondegenerate linear fractional transformation.

\begin{lemma}\label{lem:solve}
Let \(F\) be a finite field of odd characteristic. Let
 \(z,w\in F\setminus \{1\}\) and \(\lambda,\mu\in F\setminus\{0,1\} \). Suppose that 
\begin{equation}\label{eq-linear sqaure}
	\frac{(z-\lambda)^2}{\lambda(z-1)^2}
 =
 \frac{(w-\mu)^2}{\mu(w-1)^2}.
\end{equation}
If \(d\in F\) satisfies \(d^2=\mu/\lambda\), then, after replacing \(d\) by
\(-d\) if necessary, one has
\[
 \frac{w-\mu}{w-1}
 =
 d\frac{z-\lambda}{z-1}.
\]
Moreover, the denominator in the resulting linear fractional expression is
nonzero, and
\[
 w=T_{\lambda,d}(z).
\]
\end{lemma}

\begin{proof}
Taking square roots in \eqref{eq-linear sqaure} gives
\[
 \frac{w-\mu}{w-1}
 =
 \pm d\frac{z-\lambda}{z-1}.
\]
Replacing \(d\) by \(-d\) if necessary, we may assume that the plus sign holds.
Cross-multiplication gives
\[
 w\bigl((z-1)-d(z-\lambda)\bigr)
 =
 \mu(z-1)-d(z-\lambda).
\]
If the coefficient of \(w\) is zero, then
\[
 z-1=d(z-\lambda).
\]
Substituting this into the right-hand side gives
\[
 \mu(z-1)-d(z-\lambda)=(\mu-1)(z-1)\ne0,
\]
because \(\mu\ne1\) and \(z\ne1\). This is impossible. Hence the coefficient of
\(w\) is nonzero. Solving for \(w\), and using \(\mu=\lambda d^2\), gives
\[
 w=
 \frac{\lambda d^2(z-1)-d(z-\lambda)}
 {(z-1)-d(z-\lambda)}
 =
 \frac{d(\lambda d-1)z+\lambda d(1-d)}
 {(1-d)z+\lambda d-1}
 =
 T_{\lambda,d}(z).
\]
Moreover, the determinant of \(T_{\lambda,d}\) is
\[
\begin{aligned}
\Delta_{\lambda,d}
=
d(\lambda d-1)^2-\lambda d(1-d)^2=
d(\lambda-1)(\lambda d^2-1)
=
d(\lambda-1)(\mu-1)\neq0.
\end{aligned}
\]
Hence \(T_{\lambda,d}\) is a nondegenerate linear fractional transformation.
\qed 
\end{proof}

We now apply the linear fractional relation to the three possible types of
collisions. We first deal with collisions inside \(C_-\), then collisions inside
\(C_+\), and finally collisions between the two odd cosets.

\begin{lemma}\label{lem:internal-minus}
If \(z,w\in C_-\) and \(P_N(z)=P_N(w)\), then
\[
 w=z\qquad\text{or}\qquad w=z^{-1}.
\]
\end{lemma}

\begin{proof}
Put
\[
\lambda=\lambda_-(z)=z^{r^2+r+1},
\qquad
\mu=\lambda_-(w)=w^{r^2+r+1}.
\]
By Lemma~\ref{lem:collapse-minus}, both \(\lambda\) and \(\mu\) are nonsquares
in \(\F_r^*\), and the equality \(P_N(z)=P_N(w)\) gives
\[
 \frac{(z-\lambda)^2}{\lambda(z-1)^2}
 =
 \frac{(w-\mu)^2}{\mu(w-1)^2}.
\]
By Lemma~\ref{lem:square-root-choices} \textup{(i)}, choose
\(d\in\F_r^*\) such that
\(
 d^2=\frac{\mu}{\lambda}.
\)
Then Lemma~\ref{lem:solve} gives
\[
 w=T_{\lambda,d}(z).
\]
Since \(\lambda,d\in\F_r\), the coefficients of \(T_{\lambda,d}\)  lie in
\(\F_r\). Hence, we have
\[
 w^r=T_{\lambda,d}(z^r),
 \qquad
 w^{r^2}=T_{\lambda,d}(z^{r^2}).
\]
Using \(zz^rz^{r^2}=\lambda,\) or \(z^{r^2}=\frac{\lambda}{zz^r}\),
the corresponding norm relation for \(w\) is
\[
 ww^rw^{r^2}=\mu=\lambda d^2.
\]
Substituting the three linear fractional expressions gives
\[
 T_{\lambda,d}(z)T_{\lambda,d}(z^r)
 T_{\lambda,d}\!\left(\frac{\lambda}{zz^r}\right)
 =
 \lambda d^2.
\]
By Lemma~\ref{app:minus}, with \(X=z\) and \(Y=z^r\), we obtain
\[
 d^2\lambda(d-1)(d\lambda-1)(d^2\lambda-1)
 (z-1)(z^r-1)(zz^r-\lambda)=0.
\]

We analyze the factors in this product.  The factors \(d=1\) and \(d\lambda=1\)
give \(w=z\) and \(w=z^{-1}\), respectively.  The factor \(d^2\lambda=1\)
would give \(\mu=1\), contradicting that \(\mu\) is a nonsquare in \(\F_r^*\).
The remaining factors are impossible: \(z=1\) is excluded by \(z\in C_-\);
\(z^r=1\) implies \(z=1\); and \(zz^r=\lambda\), together with
\(zz^rz^{r^2}=\lambda\), implies \(z^{r^2}=1\), hence again \(z=1\).
Therefore, only \(w=z\) or \(w=z^{-1}\) can occur.
\qed
\end{proof}

\begin{lemma}\label{lem:internal-plus}
If \(z,w\in C_+\) and \(P_N(z)=P_N(w)\), then \(w=z\) or \(w=z^{-1}\).
\end{lemma}

\begin{proof}
Put
\[
\lambda=\lambda_+(z)=z^{r^2-r+1},
\qquad
\mu=\lambda_+(w)=w^{r^2-r+1}.
\]
By Lemma~\ref{lem:collapse-plus}, we have
\[
 \lambda,\mu\in\mu_{r+1},
 \qquad
 \lambda^{(r+1)/2}=\mu^{(r+1)/2}=-1,
\]
and the equality \(P_N(z)=P_N(w)\) gives
\[
 \frac{(z-\lambda)^2}{\lambda(z-1)^2}
 =
 \frac{(w-\mu)^2}{\mu(w-1)^2}.
\]
By Lemma~\ref{lem:square-root-choices} \textup{(ii)}, choose
\(d\in\mu_{r+1}\) such that
\(
 d^2=\mu/\lambda.
\)
Then
\[
 d^r=d^{-1},
 \qquad
 \lambda^r=\lambda^{-1}.
\]
By Lemma~\ref{lem:solve}, we have
\[
 w=T_{\lambda,d}(z).
\]
Taking \(r\)-Frobenius powers gives
\[
 w^r=T_{\lambda^{-1},d^{-1}}(z^r),
 \qquad
 w^{r^2}=T_{\lambda,d}(z^{r^2}).
\]
Since \(\lambda=z^{r^2-r+1}\), we have
\[
 z^{r^2}=\frac{\lambda z^r}{z}.
\]
The corresponding relation for \(w\) is
\[
 w^{r^2-r+1}=\mu=\lambda d^2,
\]
or equivalently
\[
 ww^{r^2}(w^r)^{-1}=\lambda d^2.
\]
Substituting the three linear fractional expressions and using
Lemma~\ref{app:plus}, with \(X=z\) and \(Y=z^r\), gives
\[
 d^2\lambda(d-1)(d\lambda-1)(d^2\lambda-1)
 (z-1)(z^r-1)(z-\lambda z^r)=0.
\]

We again examine the factors. The factors \(d=1\) and \(d\lambda=1\) give  \(w=z\) and \(w=z^{-1}\), respectively.
If
\(d^2\lambda=1\), then \(\mu=\lambda d^2=1\), contradicting
\(\mu^{(r+1)/2}=-1\).
The remaining factors are impossible:
\(z-1\) is excluded by \(z\in C_+\);
\(z^r=1\) implies \(z=1\); and
\(z=\lambda z^r\), together with \(z^{r^2}z^{-r}z=\lambda\), implies
\( z^{r^2}=1\), hence again  \(z=1\). Therefore, only \(w=z\) or
\(w=z^{-1}\) can occur.
\qed
\end{proof}

\begin{lemma}\label{lem:cross}
There do not exist \(z\in C_-\) and \(w\in C_+\) such that
\[
 P_N(z)=P_N(w).
\]
\end{lemma}

\begin{proof}
Suppose, to the contrary that such \(z,w\) exist. Put
\[
\lambda=\lambda_-(z)=z^{r^2+r+1},
\qquad
\mu=\lambda_+(w)=w^{r^2-r+1}.
\]
By Lemmas~\ref{lem:collapse-minus} and~\ref{lem:collapse-plus}, we have
\[
 \lambda\in\F_r^*
 \quad\text{is a nonsquare},\qquad
 \mu\in\mu_{r+1},
 \qquad
 \mu^{(r+1)/2}=-1,
\]
and the equality \(P_N(z)=P_N(w)\) gives
\[
 \frac{(z-\lambda)^2}{\lambda(z-1)^2}
 =
 \frac{(w-\mu)^2}{\mu(w-1)^2}.
\]
By Lemma~\ref{lem:square-root-choices} \textup{(iii)}, choose
\(d\in\F_{r^2}^*\) such that
\(
 d^2=\mu/\lambda.\)
Since \(\lambda\) is a nonsquare in \(\F_r\), and
\(\mu^{(r+1)/2}=-1\), we get
\[
d^{r+1}=\mu^{(r+1)/2}\lambda^{-(r+1)/2}=-\lambda^{-(r-1)/2}\lambda^{-1}=\lambda^{-1}.
\]
Thus, we have
\begin{equation}\label{eq:d-cross}
 d^r=\frac1{\lambda d},
 \qquad
 d^{r^2}=d.
\end{equation}
From Lemma~\ref{lem:solve}, it follows that
\[
 w=T_{\lambda,d}(z).
\]
Taking \(r\)-Frobenius powers and using \eqref{eq:d-cross}, we obtain
\[
 w^r=T_{\lambda,1/(\lambda d)}(z^r),
 \qquad
 w^{r^2}=T_{\lambda,d}(z^{r^2}).
\]
Since \(z\in C_-\), we have \(zz^rz^{r^2}=\lambda\), and hence
\[
  z^{r^2}=\frac{\lambda}{zz^r}.
\]
Since \(w\in C_+\), the relation \(w^{r^2-r+1}=\mu=\lambda d^2\) becomes
\[
 ww^{r^2}(w^r)^{-1}=\lambda d^2.
\]
Substituting the three linear fractional expressions and using Lemma~\ref{app:cross}, with \(X=z\) and \(Y=z^r\), gives
\[
 d^2\lambda(d-1)(d\lambda-1)(d^2\lambda-1)
 (z-1)(z^r-1)(zz^r-\lambda)=0.
\]
The factor \(d^2\lambda-1\) is impossible, since it would give \(\mu=\lambda d^2=1\), contrary to \(\mu^{(r+1)/2}=-1\).
The factors \(z-1\), \(z^r-1\) and \(zz^r-\lambda\) are excluded exactly as in the proof of Lemma \ref{lem:internal-minus}. Thus only \(d=1\) or \(d\lambda=1\) can occur. In the first case \(w=z\), so \(w\in C_-\cap C_+\). In the second case \(w=z^{-1}\); since \(C_-\) is invariant under inversion, again \(w\in C_-\cap C_+\). Both cases contradict \(C_-\cap C_+=\emptyset\). Hence, no
cross-coset collision exists.
\qed 
\end{proof}

Combining Lemmas~\ref{lem:internal-minus}, \ref{lem:internal-plus}, and
\ref{lem:cross}, we conclude that \(P_N\) is injective on
\[
(C_-\cup C_+)/\langle z\mapsto z^{-1}\rangle.
\]
This establishes the injectivity condition in Proposition~\ref{prop:square-map-criterion} for the positive representative of the Henderson--Matthews sign class.

\section{Proof of the main theorem}\label{sec:5}

We now are ready to prove Theorem~\ref{thm}. Let \(a\in\F_q^*\) be a nonsquare and put \(N=k+1\). Since $N$ is congruent modulo $q-1$ to either $r(r+1)$ or $-r(r+1)$, and both $q-1$ and $r(r+1)$ are even, $N$ is even.

Choose a positive integer $N_0$ satisfying \[
N_0\equiv r(r+1)\pmod{q-1},
\qquad
N_0\equiv r(r-1)\pmod{q+1}.
\] Such an \(N_0\) exists by the Chinese remainder theorem, since
$\gcd(q-1,q+1)=2$
and both prescribed residues are even. In particular, \(N_0\) is even.

By Lemma \ref{lem:sign-square}, $P_N(z)=P_{N_0}(z)$ for every $z\in C_-\cup C_+$.
Lemma~\ref{lem:zero} shows that  \(P_{N_0}\) vanishes on \(C_-\cup C_+\) only at
\(z=-1\). Moreover,  Lemmas~\ref{lem:internal-minus},
\ref{lem:internal-plus}, and \ref{lem:cross} show that   \(P_{N_0}\) is injective on
\[
(C_-\cup C_+)/\langle z\mapsto z^{-1}\rangle
\]
away from the zero orbit. The same properties therefore hold for $P_N$.

The odd-coset square-map criterion in Proposition~\ref{prop:square-map-criterion}  now implies that
\(E_{N-1}(X,a)=E_{k}(X,a)\) is a permutation polynomial over \(\F_q\). This proves the main theorem, and hence confirms the Henderson--Matthews conjecture.












\appendix

\section{Factorization identities}
\label{app:factorization-identities}

This appendix records the factorization identities used in the
linear fractional rigidity argument. Throughout the appendix, put
\[
T_{\lambda,d}(X)=
\frac{d(\lambda d-1)X+\lambda d(1-d)}{(1-d)X+\lambda d-1}.
\]
We shall use the abbreviations \(A=\lambda d-1\), and \(B=1-d\).
Then we have
\[
T_{\lambda,d}(X)=d\,\frac{AX+\lambda B}{BX+A}.
\]
In the following lemmas, ``the numerator'' means the numerator obtained after
writing the rational expression over the displayed common denominator.

\begin{lemma}\label{app:minus}
Let
\[
Z=\frac{\lambda}{XY}.
\]
Then
\[
T_{\lambda,d}(X)T_{\lambda,d}(Y)T_{\lambda,d}(Z)-\lambda d^2
\]
has numerator
\[
-d^2\lambda(d-1)(d\lambda-1)(d^2\lambda-1)
(X-1)(Y-1)(XY-\lambda)
\]
over the common denominator
\[
(BX+A)(BY+A)(B\lambda+AXY).
\]
\end{lemma}

\begin{proof}
With \(Z=\lambda/(XY)\), we have
\[
AZ+\lambda B=\frac{\lambda(A+BXY)}{XY},
\qquad
BZ+A=\frac{B\lambda+AXY}{XY}.
\]
Therefore the numerator over the displayed common denominator is
\(d^2\lambda H_-(X,Y)\), where
\[
\begin{aligned}
H_-(X,Y)
&=d(AX+\lambda B)(AY+\lambda B)(A+BXY)  \\
&\quad -(BX+A)(BY+A)(B\lambda+AXY).
\end{aligned}
\]
We claim that
\[
H_-(X,Y)=
-(d-1)(d\lambda-1)(d^2\lambda-1)(X-1)(Y-1)(XY-\lambda).
\]

First, \(H_-(1,Y)=0\). Indeed,
\[
A+\lambda B=\lambda-1,
\qquad
A+B=d(\lambda-1),
\]
and
\[
(AY+\lambda B)(A+BY)=(BY+A)(B\lambda+AY).
\]
By symmetry, \(H_-(X,1)=0\). Next, if \(XY=\lambda\), then \(Z=1\). Since
\[
T_{\lambda,d}(1)=1,
\qquad
T_{\lambda,d}(X)T_{\lambda,d}\!\left(\frac{\lambda}{X}\right)
=\lambda d^2,
\]
we have \(H_-(X,\lambda/X)=0\). Hence, \((X-1)(Y-1)(XY-\lambda)\) divides \(H_-(X,Y)\).

Both \(H_-(X,Y)\) and
\((X-1)(Y-1)(XY-\lambda)\) have degree at most two in each of \(X\) and \(Y\).
Thus, the quotient is a constant. Comparing the coefficient of \(X^2Y^2\), we
obtain
\[
dA^2B-AB^2
=
AB(dA-B)
=
-(d-1)(d\lambda-1)(d^2\lambda-1).
\]
This proves the factorization of \(H_-(X,Y)\), and hence the stated numerator.
\qed 
\end{proof}

\begin{lemma}\label{app:plus}
Let
\[
Z=\frac{\lambda Y}{X}.
\]
Then
\[
T_{\lambda,d}(X)T_{\lambda,d}(Z)
T_{\lambda^{-1},d^{-1}}(Y)^{-1}-\lambda d^2
\]
has numerator
\[
d^2\lambda(d-1)(d\lambda-1)(d^2\lambda-1)
(X-1)(Y-1)(X-\lambda Y)
\]
over the common denominator
\[
(BX+A)(AX+\lambda BY)(AY+B).
\]
\end{lemma}

\begin{proof}
First, note that
\[
\lambda^{-1}d^{-1}-1=-\frac{A}{\lambda d},
\qquad
1-d^{-1}=-\frac{B}{d}.
\]
Hence
\[
T_{\lambda^{-1},d^{-1}}(Y)
=
d^{-1}\frac{AY+B}{\lambda BY+A},
\]
and therefore
\[
T_{\lambda^{-1},d^{-1}}(Y)^{-1}
=
d\,\frac{\lambda BY+A}{AY+B}.
\]
Also, with \(Z=\lambda Y/X\),
\[
AZ+\lambda B=\frac{\lambda(AY+BX)}{X},
\qquad
BZ+A=\frac{\lambda BY+AX}{X}.
\]
Thus the numerator over the displayed common denominator is
\(d^2\lambda H_+(X,Y)\), where
\[
\begin{aligned}
H_+(X,Y)
&=d(AX+\lambda B)(AY+BX)(A+\lambda BY)  \\
&\quad -(BX+A)(AX+\lambda BY)(AY+B).
\end{aligned}
\]
We claim that
\[
H_+(X,Y)=
(d-1)(d\lambda-1)(d^2\lambda-1)(X-1)(Y-1)(X-\lambda Y).
\]

We first detect the three factors. If \(X=1\), then \(Z=\lambda Y\). A direct
calculation from the displayed formulas gives
\[
T_{\lambda,d}(\lambda Y)
=
\lambda d^2\,T_{\lambda^{-1},d^{-1}}(Y),
\]
and since \(T_{\lambda,d}(1)=1\), we obtain \(H_+(1,Y)=0\). Hence \(X-1\)
divides \(H_+(X,Y)\).

If \(Y=1\), then \(Z=\lambda/X\). Using
\[
T_{\lambda,d}(1)=1,
\qquad
T_{\lambda,d}(X)T_{\lambda,d}\!\left(\frac{\lambda}{X}\right)
=\lambda d^2,
\]
we get \(H_+(X,1)=0\). Hence \(Y-1\) divides \(H_+(X,Y)\).

Finally, if \(X=\lambda Y\), then \(Z=1\). The identity
\[
T_{\lambda,d}(\lambda Y)
=
\lambda d^2\,T_{\lambda^{-1},d^{-1}}(Y)
\]
again gives \(H_+(\lambda Y,Y)=0\). Thus \(X-\lambda Y\) divides
\(H_+(X,Y)\).

Both \(H_+(X,Y)\) and
\((X-1)(Y-1)(X-\lambda Y)\) have degree at most two in each of \(X\) and \(Y\).
Therefore the quotient is a constant. Comparing the coefficient of \(X^2Y\),
we obtain
\[
(d-1)(d\lambda-1)(d^2\lambda-1).
\]
This proves the factorization of \(H_+(X,Y)\), and hence the stated numerator.
\qed
\end{proof}

\begin{lemma}\label{app:cross}
Let
\[
Z=\frac{\lambda}{XY},
\qquad
d'=\frac1{\lambda d}.
\]
Then
\[
T_{\lambda,d}(X)T_{\lambda,d}(Z)
T_{\lambda,d'}(Y)^{-1}-\lambda d^2
\]
has numerator
\[
-d^2\lambda(d-1)(d\lambda-1)(d^2\lambda-1)
(X-1)(Y-1)(XY-\lambda)
\]
over the common denominator
\[
(BX+A)(BY+A)(B\lambda+AXY).
\]
\end{lemma}

\begin{proof}
Since \(d'=1/(\lambda d)\), we have
\[
\lambda d'-1=\frac{1-d}{d}=\frac{B}{d},
\qquad
1-d'=\frac{\lambda d-1}{\lambda d}=\frac{A}{\lambda d}.
\]
Thus
\[
T_{\lambda,d'}(Y)
=
\frac{BY+A}{d(AY+\lambda B)},
\]
and hence
\[
T_{\lambda,d'}(Y)^{-1}
=
d\frac{AY+\lambda B}{BY+A}
=
T_{\lambda,d}(Y).
\]
Therefore
\[
T_{\lambda,d}(X)T_{\lambda,d}(Z)
T_{\lambda,d'}(Y)^{-1}-\lambda d^2
=
T_{\lambda,d}(X)T_{\lambda,d}(Y)T_{\lambda,d}(Z)-\lambda d^2.
\]
Since \(Z=\lambda/(XY)\), the result follows directly from
Lemma~\ref{app:minus}.
\qed
\end{proof}

\end{document}